\documentclass[11pt]{article}

\usepackage{amsmath}
\usepackage{amssymb}
\usepackage{eucal}

\usepackage{stmaryrd}

\begin{document}
                                    \baselineskip 16pt

\title{On the Lattice of $\sigma_{\frak{I}}$-pairs\thanks{The research
 was carried out within the framework of the State Scientific Research
 Program "Convergence --- 2030"
with financial support from the National Academy of Sciences of Belarus and the Ministry of Education of the
Republic of Belarus (projects 20260384, 20261952).} }

\author            
{ Alexander  N. Skiba \\
{\small Department of Applied Mathematics and Computer Science, 
 Francisk Skorina Gomel State University,}\\   
{\small Gomel 246019, Belarus}\\
{\small Gomel Branch of the Institute
 of Mathematics of the National Academy of Sciences of Belarus,}\\   
{\small Gomel 246652, Belarus}\\ 
{\small E-mail: alexander.skiba49@gmail.com}}

\date{}
\maketitle

\begin{abstract} In this article, $G$ always denotes a finite group.

  A \emph{$\sigma_{\mathfrak{I}}$-pair} is any pair
 $\sigma, \mathfrak{I}$, where $\sigma = \{\sigma_i \mid i \in I = \{0\} \cup I\}$
 is a partition of the set of all primes $\mathbb{P}$ and $\mathfrak{I}$ is
 a complete class of groups (in the sense of Wielandt) satisfying the condition
 $\pi(\mathfrak{I}) = \sigma_0$.

On the set $\sigma_{\mathfrak{I}}(\mathbb{P})$ consisting of all
 $\sigma_{\mathfrak{I}}$-pairs, we define a partial order $\leq$ as
 follows: for any two $\sigma_{\mathfrak{I}}$-pairs $\sigma^*_{\mathfrak{I}^*}$ and
 $\sigma^{**}_{\mathfrak{I}^{**}}$, where
 $\sigma^* = \{\sigma_i^* \mid i \in I^* = \{0\} \cup I^*\}$ and
 $\sigma^{**} = \{\sigma_j^{**} \mid j \in I^{**} = \{0\} \cup I^{**}\}$,
 we set $\sigma^*_{\mathfrak{I}^*} \leq \sigma^{**}_{\mathfrak{I}^{**}}$
 if and only if $\mathfrak{I}^* \subseteq \mathfrak{I}^{**}$ and, for every
 $i \in I^* \setminus \{0\}$, there exists  $j \in I^{**}$ such that
 $\sigma_i^* \subseteq \sigma_j^{**}$.

A group $G$ is called:
(i) $\sigma_{\mathfrak{I}}$-primary if $G$ is a $\sigma_i$-group for some $i \in I$ 
 and $G \in \mathfrak{I}$ if $i = 0$; (ii)~$\sigma_{\mathfrak{I}}$-nilpotent if every
 chief factor $H/K$ of  $G$ is $\sigma_{\mathfrak{I}}$-central in $G$, that is,
 the semidirect product $(H/K) \rtimes (G/C_G(H/K))$ is a
 $\sigma_{\mathfrak{I}}$-primary group.

A subgroup $A$ of $G$ is $\sigma_{\mathfrak{I}}$-subnormal in $G$ if there
 exists a chain $A = A_0 \leq A_1 \leq \cdots \leq A_n = G$ such that, for each
 $i \in \{1, \ldots, n\}$, either $A_{i-1} \trianglelefteq A_i$ or the section
 $A_i/(A_{i-1})_{A_i}$ is a $\sigma_{\mathfrak{I}}$-primary group.

Let $\Sigma = \{\sigma^j_{\mathfrak{I}_j} \mid j \in J\}$
 be a set of $\sigma_{\mathfrak{I}}$-pairs, and let $\mathfrak{X}$
 be an arbitrary collection of groups. We prove that:   (i) if
$\Sigma$ is the set of all
$\sigma _{\frak{I}}$-pairs such that every group in $\frak{X}$ is
$\sigma ^{j}_{\frak{I}_{j}}$-nilpotent for all $j\in J$, then
with respect to $\leq $ there exists a least element in $\Sigma$;
 (ii) if $\Sigma$ is the set of all $\sigma_{\mathfrak{I}}$-pairs
 such that every subgroup $A \in \mathcal{X} \subseteq \mathcal{L}(G)$
 is $\sigma^j_{\mathfrak{I}_j}$-subnormal in $G$ for all $j \in J$, 
then there exists a least element in $\Sigma$ with respect to $\leq$. We
 also provide a   description of such smallest elements.

       \end{abstract}


\let\thefootnote\thefootnoteorig

\section{Introduction}

In this article, all groups are finite  and $G$
 always denotes a finite group; $\pi(G)$ is the set of 
all primes  dividing the order $|G|$ of  $G$,
 and $\pi(\mathfrak{F}) := \bigcup_{G \in \mathfrak{F}}
 \pi(G);$ $\mathcal{L}(G)$ is the lattice of all subgroups of 
$G$.

Following Wielandt \cite{Wi}, we say that a class of groups
 $\mathfrak{F}$ is \emph{complete} if it is closed under extensions, 
epimorphic images, and subgroups.

If $\sigma = \{\sigma_i \mid i \in I\}$ is a partition of the set
 of primes $\mathbb{P}$, then we use the symbol 
$\sigma(G)$ to denote the set $\{\sigma_i \mid \sigma_i \cap \pi(G) \neq \emptyset\}$.

{\bf Definition 1.1.} A \emph{$\sigma_{\mathfrak{I}}$-pair }
 is any pair $\sigma, \mathfrak{I}$, where
$$\sigma = \{\sigma_i \mid i \in I = \{0\} \cup I\}$$
is a partition of  $\mathbb{P}$ and $\mathfrak{I}$ is a complete class
 of groups satisfying the condition $\pi(\mathfrak{I}) = \sigma_0$.

  {\bf Remark 1.2.} (i) We will also use the term
 \emph{$\sigma_{\frak{I}}$-pair} as a general designation
 for pairs of this type.

(ii) In what follows, we will always omit the symbol $\frak{I}$ 
in all definitions and notations whenever $\frak{I}$ is 
the class of all $\sigma_0$-groups (note, incidentally, 
that in view of Burnside's $p^aq^b$-theorem and the
 Feit--Thompson's theorem on the solubility of groups of odd
 order, we are always dealing with such a situation if  either
 $|\sigma_0| \leq 2$ or $2 \notin \sigma_0$).

(iii) In view of Part (ii), we will always assume that $2 \in \sigma_0$.

(iv) By a \emph{$\sigma_{\frak{I}}$-property} of a group, we mean any
 property of the group that depends on $\sigma_{\frak{I}}$ and does not
 impose any restrictions on $\sigma_{\frak{I}}$. In particular, a
 \emph{$\sigma$-property} of a group is any property of the group
 that depends on the partition $\sigma$ of  $\mathbb{P}$ and does
 not impose any restrictions on $\sigma$.

The study of $\sigma_{\frak{I}}$-properties traces back to the
 author's surveys \cite{commun, ital} and recent papers
 \cite{iv, 2026, prepr2026}; the following concepts serve
 as the foundation for the theory of $\sigma_{\frak{I}}$-properties.

{\bf Definition 1.3.} A group $G$ is called:

(i) $\sigma_{\frak{I}}$-primary if $G$ is a $\sigma_i$-group
 for some $i \in I$ and  $G \in \frak{I}$ if $i=0$;

(ii) $\sigma_{\frak{I}}$-nilpotent if every chief factor
 $H/K$ of $G$ is \emph{$\sigma_{\frak{I}}$-central} in $G$, that is,
 the semidirect product $(H/K) \rtimes (G/C_G(H/K))$ is $\sigma_{\frak{I}}$-primary;

(iii) \emph{$\sigma_{\frak{I}}$-soluble} if every chief factor of
 $G$ is $\sigma_{\frak{I}}$-primary.

(iv) A subgroup $A$ of  $G$ is called
 \emph{$\sigma_{\frak{I}}$-subnormal} in $G$ if there exists a chain 
 $$A = A_0 \leq A_1 \leq \cdots \leq A_n = G$$ such that, for each
 $i \in \{1, \ldots, n\}$, either
 $A_{i-1} \trianglelefteq A_i$ or  the section
 $A_i/(A_{i-1})_{A_i}$ is $\sigma_{\mathfrak{I}}$-primary.

{\bf Remark 1.4.} Let $G \neq 1$
and $\sigma(G) = \{\sigma_{i_1}, \ldots, \sigma_{i_t}\}$.
Then $G$ is
$\sigma_{\mathfrak{I}}$-nilpotent if and only if
$G = H_1 \times \cdots \times H_t$,
where $H_j$ is a Hall $\sigma_{i_j}$-subgroup
of the group $G$ for all $j = 1, \ldots, t$,
and
$H_k \in \mathfrak{I}$ for $i_k = 0$
 (see \cite[Theorem 0.19(ix) and Lemma 1.1]{prepr2026}).

{\bf Example 1.5.} (i) A subgroup $A$ of  $G$ is called
\emph{$\mathfrak{X}$-subnormal in the sense of Kegel}
\cite{500} or \emph{$K$-$\mathfrak{X}$-subnormal} \cite{15} in $G$
if there exists a chain of subgroups $$A=A_{0} \leq A_{1}
\leq \cdots \leq A_{n}=G$$ 
such that, for each $i \in \{1, \ldots, n\}$, either $A_{i-1} \trianglelefteq A_{i}$
or  $A_{i}/(A_{i-1})_{A_{i}} \in \mathfrak{X}$.

In \cite{500}, Kegel studied
$\mathfrak{X}$-subnormal subgroups
for the case where $\mathfrak{X}$ is a complete class of groups.
It is straightforward to show \cite{prepr2026}
that, in this case,
a subgroup $A$  is $K$-$\mathfrak{X}$-subnormal in
$G$ if and only if $A$ is
$\sigma_{\mathfrak{X}}$-subnormal in $G$, where:
$\sigma = \{\sigma_{0}, \{p_{1}\}, \{p_{2}\}, \ldots\}$,
 $\sigma_{0} = \pi(\mathfrak{X})$,
and   
$\{p_{1}, p_{2}, \ldots \}= \Bbb{P}\setminus \sigma _{0}$.

(ii) In the limiting case, where $\sigma=\{\mathbb{P}\}$, we have
 $\sigma_0 = \mathbb{P}$. Let $\mathfrak{I}$ be a complete class
 of groups satisfying the condition $\pi(\mathfrak{I}) = \sigma_0 = \mathbb{P}$.
 Note, incidentally, that if, for example, $\sigma^*$ is
 an arbitrary partition of $\mathbb{P}$ and $\mathfrak{S}_{\sigma^*}$ is the
 class of all $\sigma^*$-soluble groups, then the
 class $\mathfrak{S}_{\sigma^*}$ is complete and
 $\pi(\mathfrak{S}_{\sigma^*}) = \sigma_0 = \mathbb{P}$.

Therefore a group $G$ is $\sigma_{\mathfrak{I}}$-primary (respectively,
 $\sigma_{\mathfrak{I}}$-nilpotent, $\sigma_{\mathfrak{I}}$-soluble) if and
 only if $G \in \mathfrak{I}$; a subgroup $A$ of  $G$ is
 $\sigma_{\mathfrak{I}}$-subnormal in $G$ if and only if there exists a chain
  \mbox{$A = A_0 \leq A_1 \leq \cdots \leq A_n = G$} such that, for
 each $i \in \{1, \ldots, n\}$, either $A_{i-1} \trianglelefteq A_i$ or the section 
  $A_i/(A_{i-1})_{A_i} \in \mathfrak{I}$. Consequently, $A$ is
 $\sigma_{\mathfrak{I}}$-subnormal in $G$
 if and only if $A$ is $K$-$\mathfrak{I}$-subnormal in $G$.

(iii) In the second limiting case, where
 $\sigma = \sigma^{1} := \{\{2\}, \{3\}, \{5\}, \ldots \}$,
 $\sigma_{0} = \{2\}$, and, consequently, $\mathfrak{I}$ is the class of all $2$-groups.

A group $G$ is $\sigma_{\mathfrak{I}}$-primary (respectively,
 $\sigma_{\mathfrak{I}}$-nilpotent, $\sigma_{\mathfrak{I}}$-soluble)
 if and only if $G$ is a $p$-group for some prime $p$ (respectively, $G$ 
is  nilpotent,  soluble);
a subgroup $A$ of  $G$ is $\sigma_{\mathfrak{I}}$-subnormal in $G$ if
 and only if $A$ is subnormal in $G$.

(iv) Let $|\sigma|=2$ and $\sigma =\sigma ^{\pi, \pi'}:=\{\sigma _{0},
 \sigma _{1}\}$, where $2\in \sigma _{0}=\pi'$ and $\sigma _{1}=\pi$.
 Let $\frak{I}$ be a complete class of groups such that $\pi (\frak{I})=\sigma _{0}$.

In this case, a group $G$ is: $\sigma ^{\pi, \pi'} _{\frak{I}}$-primary if and only
 if $G$ is either an $\frak{I}$-group or a
 $\pi$-group; $\sigma ^{\pi, \pi'} _{\frak{I}}$-soluble
(respectively,
$\sigma ^{\pi, \pi'} _{\frak{I}}$-nilpotent) if and only if
every chief factor of $G$ is either an $\frak{I}$-group or a $\pi$-group
(respectively, $G=H_{0}\times H_{1}$, where
$H_{0}\in \frak{I}$ and
$H_{1}$ is a Hall $\pi$-subgroup of $G$).

A subgroup $A$ is $\sigma ^{\pi, \pi'} _{\frak{I}}$-subnormal
in $G$ if and only if
there exists a chain $$
A=A_{0} \leq A_{1} \leq \cdots \leq 
A_{n}=G,$$ where either $A_{i-1} \trianglelefteq A_{i}$ or the section
$A_{i}/(A_{i-1})_{A_{i}}$ is an $\frak{I}$-group or a $\pi$-group
for all $i=1, \ldots , n$.

In particular, $G$ is: $\sigma ^{\pi, \pi'}$-primary if and
only if $G$ is either a $\pi$-group or a $\pi'$-group;
$\sigma ^{\pi, \pi'}$-soluble  (respectively,
$\sigma ^{\pi, \pi'}$-nilpotent)
if and only if
every chief factor of $G$ is either a $\pi$-group or a $\pi'$-group
(respectively, $G=H_{0}\times H_{1}$, where
$H_{1}$ is a Hall $\pi$-subgroup of $G$).

A subgroup $A$ is $\sigma ^{\pi, \pi'}$-subnormal
 in $G$  if and only if
 there exists a chain $$A=A_{0} \leq A_{1} \leq \cdots \leq A_{n}=G$$
 in $G$ such that, for all $i=1, \ldots , n$, either
 $A_{i-1} \trianglelefteq A_{i}$ or the section
 $A_{i}/(A_{i-1})_{A_{i}}$ is a $\sigma _{0}$-group or a $\sigma _{1}$-group.

(v) Now, let
$$\sigma =\sigma ^{1, \pi'}:=\{\sigma _{0}, \{p_{1}\}, \{p_{2}\}, \ldots\},$$ where
$\pi=\{p_{1}, p_{2}, \ldots \}=\mathbb{P}\setminus \sigma _{0}$. Let
$\frak{I}$ be a complete class of groups such that $\pi (\frak{I})=\sigma _{0}=\pi'$.

Then $G$ is:
$\sigma ^{1, \pi'} _{\frak{I}}$-primary if and only if $G$ is either an
$\frak{I}$-group or a $p$-group for some $p\in \pi$;
 $\sigma ^{1, \pi'} _{\frak{I}}$-soluble
(respectively,
$\sigma ^{1, \pi'} _{\frak{I}}$-nilpotent) if and only if
every chief factor of $G$ is either an
$\frak{I}$-group or a $p$-group for some $p\in \pi$
(respectively, $G=F(G)\times H$, where $F(G)$ is a Hall $\pi$-subgroup of $G$ and
$H\in \frak{I}$).

A subgroup $A$ of a group $G$ is $\sigma ^{1, \pi'} _{\frak{I}}$-subnormal in $G$
if and only if
$A$ is $K$-$\frak{I}$-subnormal in $G$.

{\bf Definition 1.6.} We say that:

(i) a collection of groups ${\mathfrak{X}}$ is
$\sigma_{\mathfrak{I}}$-nilpotent ($\sigma_{\mathfrak{I}}$-soluble)
if every group in ${\mathfrak{X}}$ is
$\sigma_{\mathfrak{I}}$-nilpotent (respectively, $\sigma_{\mathfrak{I}}$-soluble);

(ii) a set of subgroups ${\cal X}$ of  $G$ is
$\sigma_{\mathfrak{I}}$-subnormal in $G$ if
every subgroup $A \in {\cal{X}}$ is $\sigma_{\mathfrak{I}}$-subnormal
in $G$.

In light of Example 1.5(ii), the following questions arise quite naturally.

{\bf Question 1.7.} {\sl Let $\mathfrak{X}$ be an arbitrary collection of groups.}

(i) {\sl Does there exist, in some sense, a "minimal" $\sigma_{\mathfrak{I}}$-pair
 such that $\mathfrak{X}$ is $\sigma_{\mathfrak{I}}$-nilpotent
 (or, respectively, $\sigma_{\mathfrak{I}}$-soluble)?} And if so,

(ii) {\sl what is this minimal $\sigma_{\mathfrak{I}}$-pair?}

{\bf Question 1.8.} {\sl Let $A$ be a subgroup of $G$.}

(i) {\sl Does there exist, in some sense, a "minimal" $\sigma_{\mathfrak{I}}$-pair
 such that $A$ is $\sigma_{\mathfrak{I}}$-subnormal in $G$?} And if so,

(ii) {\sl what is this minimal $\sigma_{\mathfrak{I}}$-pair?}

In this paper, we provide an answer to Question 1.7 and a partial answer to
 Question 1.8.

\section{ The Lattice of $\sigma_{\frak{I}}$-pairs}

In what follows, $\sigma_{\frak{I}}(\mathbb{P})$ denotes
 the set of all $\sigma_{\frak{I}}$-pairs and $\sigma(\mathbb{P})$
is  the set of all partitions of $\mathbb{P}$.

{\bf Definition 2.1.} For any two $\sigma_{\frak{I}}$-pairs
 $\sigma^*_{\frak{I}^*}$ and $\sigma^{**}_{\frak{I}^{**}}$,
 where $\sigma^* = \{\sigma_i^* \mid i \in I^*\}$ and
 $\sigma^{**} = \{\sigma_j^{**} \mid j \in I^{**}\}$, we
 define $\sigma^*_{\frak{I}^*} \leq \sigma^{**}_{\frak{I}^{**}}$ if
 and only if $\frak{I}^* \subseteq \frak{I}^{**}$ and, for every $i \in I^* \setminus \{0\}$, there exists an index
 $j \in I^{**}$ such that $\sigma_i^* \subseteq \sigma_j^{**}$.

In particular, we write $\sigma^* \leq \sigma^{**}$ if and only if, 
 for every $i \in I^*$, there exists  $j \in I^{**}$ such that
 $\sigma_i^* \subseteq \sigma_j^{**}$.

 {\bf Remark 2.2.}
$\sigma ^{*} _{\frak{I}^{*}} \leq \sigma ^{**} _{\frak{I}^{**}}$
if and only if
${\frak{I}}^{*} \subseteq {\frak{I}}^{**} $ and $\sigma ^{*}\leq \sigma ^{**}.$

Indeed, since $$ \sigma _{0}^{*}=\pi ({\frak{I}}^{*})\subseteq
\pi ({\frak{I}}^{**})= \sigma _{0}^{**},$$ it follows from
 $\sigma ^{*} _{\frak{I}^{*}} \leq \sigma ^{**} _{\frak{I}^{**}}$ that
$\sigma ^{*}\leq \sigma ^{**}.$

Let $\frak{G}$ be the class of all groups, and
${\frak{G}}_{2}$ be the class of all $2$-groups.

The following lemma can be proved by direct verification.

{\bf Lemma 2.3.} (i) {\sl
$\langle \sigma _{\frak{I}}({\mathbb{P}}), \leq \rangle $
is a partially
ordered set with a greatest element $\{\mathbb{P}\}_{{\frak{G}}}$
and a least element $\{\{2\}, \{3\}, \{5\}, \ldots \}_{{\frak{G}}_{2}}$.

(ii) $\langle \sigma ({\mathbb{P}}), \leq \rangle $ is a partially
ordered set with a greatest element $\{\mathbb{P}\}$
and a least element $\{\{2\}, \{3\},$ $ \{5\}, \ldots \}$.}

{\bf Lemma 2.4.} \cite[p. 132]{mal}. 
{\sl If  
a partially ordered set $\langle L, \leq \rangle$
has a greatest element and if every subset of its elements has a lower
bound, then $\langle L, \leq \rangle$
is a complete lattice.}

{\bf Lemma 2.5} \cite[Theorem 0.11]{prepr2026}.
{\sl Any two of the following conditions are equivalent:
}

(1) {\sl The group $G$ is $\sigma_{\mathfrak{I}}$-nilpotent.}

(2) {\sl Every subgroup of $G$ is $\sigma_{\mathfrak{I}}$-subnormal in $G$.}

(3) {\sl Every chief factor of $G$ is $\sigma_{\mathfrak{I}}$-central in $G$.}

{\bf Lemma 2.6 } \cite[Theorem 0.19]{prepr2026}.

{\sl Let $A$, $K$, and $N$ be subgroups of $G$,
 where $A$ is $\sigma_{\mathfrak{I}}$-subnormal and $N$ is normal in $G$.}

(1) {\sl $AN/N$ is $\sigma_{\mathfrak{I}}$-subnormal in $G/N$.}

(2) {\sl If $N\leq K$ and $K/N$ is $\sigma_{\mathfrak{I}}$-subnormal
 in $G/N$, then $K$ is $\sigma_{\mathfrak{I}}$-subnormal in $G$.}

(3) {\sl $A\cap K$ is $\sigma_{\mathfrak{I}}$-subnormal in $K$.}

(4) {\sl If $K$ is a $\sigma_{\mathfrak{I}}$-subnormal subgroup of
 $A$, then $K$ is $\sigma_{\mathfrak{I}}$-subnormal in $G$.}

{\bf Proposition 2.7.} {\sl Let
$ \{\sigma ^{j}_{\frak{I}_{j}} \mid j\in J \}$ be a
set of $\sigma _{\frak{I}}$-pairs, where
$\sigma ^{j}=\{\sigma ^{j}_{k_{j}}\mid k_{j}\in K_{j}\}$ for all $j\in J$.

Let
$\frak{I}=\bigcap _{j\in J} \frak{I}_{j}$, and let 
$\bigcap _{j\in J} \sigma ^{j}:= \{\bigcap _{j\in J}
\sigma ^{j}_{k_{j}}\}$ be the set of all intersections of the form $\bigcap _{j\in J}
\sigma ^{j}_{k_{j}}$. }

(i) {\sl $\bigcap _{j\in J} \sigma ^{j}$ and
$\frak{I}$ form a $\sigma _{\frak{I}}$-pair (denoted by the
symbol $\bigcap _{j\in J}\sigma ^{j}_{\frak{I}_{j}}$). } In particular, for any two $\sigma_{\mathfrak{I}}$-pairs
$\sigma^*_{\mathfrak{I}^*}$ and $\sigma^{**}_{\mathfrak{I}^{**}}$,
where
$\sigma^* = \{\sigma^*_i \mid i \in I^*\}$ and
$\sigma^{**} = \{\sigma^{**}_j \mid j \in I^{**}\}$,
the intersection $\sigma^*_{\mathfrak{I}^*} \cap \sigma^{**}_{\mathfrak{I}^{**}}$ is a
$\sigma_{\mathfrak{I}}$-pair, where
$\mathfrak{I} = \mathfrak{I}^* \cap \mathfrak{I}^{**}$ and
$\sigma = \{\sigma^*_i \cap \sigma^{**}_j \mid i \in I^*, j \in I^{**}\}$.

(ii)  $\bigcap_{j \in J} \sigma^j_{\mathfrak{I}_j}$
is the greatest lower bound for the set $\{\sigma^j_{\mathfrak{I}_j} \mid j \in J\}$
in $\langle \sigma _{\frak{I}}({\mathbb{P}}), \leq \rangle $
. In particular,
$\langle \sigma_{\mathfrak{I}}(\mathbb{P}), \leq \rangle$
is a complete lattice.

(iii) If a collection of groups
$\mathfrak{X}$ is $\sigma^j_{\mathfrak{I}_j}$-nilpotent (respectively,
$\sigma^j_{\mathfrak{I}_j}$-soluble) for all $j \in J$,
then $\mathfrak{X}$ is $(\bigcap _{j\in J}\sigma ^{j}_{\frak{I}_{j}})$-nilpotent (respectively,
$(\bigcap _{j\in J}\sigma ^{j}_{\frak{I}_{j}})$-soluble). 

(iv)  {\sl If ${\cal X}\subseteq {\cal L}(G)$ and
${\cal X}$ is $\sigma_{\frak{I}} ^{j}$-subnormal in $G$ for all
$j\in J$, then $\cal X$ is $(\bigcap _{j\in J}\sigma ^{j}_{\frak{I}_{j}})$-subnormal in $G$.}

{\bf Proof.} The statements (i), (ii), and (iii) can be verified by direct inspection.

(iv) Suppose this statement is false and let $G$ be a counterexample of minimal order.
Let ${\cal X}=\{A_{1}, \ldots , A_{n} \}$.
Then, for some $k$, the subgroup $A=A_{k}$ is not
 $(\bigcap _{j\in J}\sigma ^{j}_{\frak{I}_{j}})$-subnormal in $G$;
consequently, $A < G$.

By the hypothesis, for each $j\in J$, there exists a chain
 of subgroups $$A=A^{j}_{0} \leq
A^{j}_{1} \leq \cdots \leq A^{j}_{r(j)}=G$$ such that
either $A^{j}_{i-1} \trianglelefteq A^{j}_{i}$
or $A^{j}_{i}/(A^{j}_{i-1})_{A^{j}_{i}}$ is a
$\sigma ^{j}_{\frak{I}_{j}}$-primary group
for all $i=1, \ldots , r(j)$. Moreover, in the latter case,
for some $k_{j}\in K_{j}$, $A^{j}_{i}/(A^{j}_{i-1})_{A^{j}_{i}}$ is a
$\sigma ^{j}_{k_{j}}$-group, and $A^{j}_{i}/(A^{j}_{i-1})_{A^{j}_{i}}\in \frak{I}_{j}$
provided that $k_{j}=0$. Since $A < G$, we may assume without loss
of generality that
$M_{j}:=A^{j}_{r(j)-1}< G$.

(1) {\sl $RA$ is $(\bigcap _{j\in J}\sigma ^{j}_{\frak{I}_{j}})$-subnormal
 in $G$ for every
 minimal normal subgroup $R$ of $G$. Consequently, $A_G = 1$.}

By Lemma 2.6(1), $RA/R$ is $\sigma^j_{\frak{I}_j}$-subnormal in $G/R$
 for all $j$; thus, $RA/R$ is $(\bigcap _{j\in J}\sigma ^{j}_{\frak{I}_{j}})$-subnormal
 in $G/R$ by
 the choice of $G$, and it follows that $RA$ is 
$(\bigcap _{j\in J}\sigma ^{j}_{\frak{I}_{j}})$-subnormal
 in $G$ by Lemma 2.6(2).

(2) {\sl $RA = G$ for every minimal normal subgroup $R$ of $G$.}

Suppose $RA < G$. By Lemma 2.6(3), $A$ is
 $\sigma^j_{\frak{I}_j}$-subnormal in $RA$ for all
 $j$; therefore, $A$ is $(\bigcap _{j\in J}\sigma ^{j}_{\frak{I}_{j}})$-subnormal
 in $RA$ by the choice of $G$. Consequently, $A$ is
 $(\bigcap _{j\in J}\sigma ^{j}_{\frak{I}_{j}})$-subnormal in $G$ by
 Lemma 2.6(4) since $RA$ is $(\bigcap _{j\in J}\sigma ^{j}_{\frak{I}_{j}})$-subnormal in
 $G$ by Statement (1), which is a contradiction. Thus, (2) holds.

(3) {\sl $(M_j)_G = 1$ for all $j \in J$.} 

Suppose that for some $j$ we have
$(M_{j})_{G} \neq 1$, and let $R$ be a minimal normal subgroup of $G$ contained in
$(M_{j})_{G}$.
Then, in view of Statements (1) and (2), $G = RA \leq M_{j} < G$, a contradiction.
Consequently, we have (3).

{\sl Final contradiction for (iv)}. Let $j \in J$. By our choice of $M_{j}$,
either $M_{j} \trianglelefteq G$
or $G/(M_{j})_{G}$ is $\sigma^{j}_{\mathfrak{I}_{j}}$-primary.
Therefore, in view of Statement (3), the group
$G \simeq G/(M_{j})_{G}$ is $\sigma^{j}_{\mathfrak{I}_{j}}$-primary, that is,
$G$ is a $\sigma^{j}_{k_{j}}$-group for some $k_{j} \in K_{j}$,
and $G \in \mathfrak{I}_{j}$ provided that $k_{j} = 0$. It follows that $G$ is an
($\bigcap_{j \in J} \sigma^{j}_{k_{j}}$)-group and $G \in \mathfrak{I}
$ provided that
$G$ is a $\sigma^{j}_{0}$-group for all $j \in J$.
Consequently, $G$ is $(\bigcap _{j\in J}\sigma ^{j}_{\frak{I}_{j}})$-primary 
 and therefore
$A$ is $(\bigcap _{j\in J}\sigma ^{j}_{\frak{I}_{j}})$-subnormal
in $G$, which leads to a contradiction. Hence, we have (iv).

The proposition is proved.

 The proof of the following statement is analogous to the
 proof of Proposition 2.7.

{\bf Proposition 2.8.} {\sl Let $\{\sigma^j \mid j \in J\}$ be an arbitrary set of
 partitions of $\mathbb{P}$, where
 $\sigma^j = \{\sigma^j_{k_j} \mid k_j \in K_j\}$ for all $j \in J$. Let
 $ \bigcap_{j \in J} \sigma^j:=\{\bigcap_{j \in J} \sigma^j_{k_j}\}$ be the set of all intersections of the
 form $\bigcap_{j \in J} \sigma^j_{k_j}$.}

(i) {\sl $ \bigcap_{j \in J} \sigma^j$ is a partition of $\mathbb{P}$.

In particular, for any two partitions $\sigma^*$ and $\sigma^{**}$ of the set
 $\mathbb{P}$, where $\sigma^* = \{\sigma^*_i \mid i \in I^*\}$ and
 $\sigma^{**} = \{\sigma^{**}_j \mid j \in I^{**}\}$,
$$\sigma = \{\sigma^*_i \cap \sigma^{**}_j \mid i \in I^*, j \in I^{**}\}$$
is a partition of the set $\mathbb{P}$.}

(ii) {\sl $\bigcap_{j \in J} \sigma^j$ is the greatest lower bound for
 $\{\sigma^j \mid j \in J\}$ in $\langle \sigma ({\mathbb{P}}), \leq \rangle $. In particular,
 $\langle \sigma(\mathbb{P}), \leq \rangle$ is a complete lattice.} 

(iii) {\sl If a collection of groups $\mathfrak{X}$ is $\sigma^j$-nilpotent
 (respectively, $\sigma^j$-soluble) for all $j \in J$, then $\mathfrak{X}$ is
 $ \bigcap_{j \in J} \sigma^j$-nilpotent (respectively, $ \bigcap_{j \in J} \sigma^j$-soluble).}

(iv) {\sl If ${\cal X}\subseteq {\cal L}(G)$  and $\cal{X}$ is
 $\sigma^j$-subnormal in $G$ for all $j \in J$, then $\cal{X}$ is
 $ \bigcap_{j \in J} \sigma^j$-subnormal in $G$.}

\ 

\section{$\mathfrak{X}$-Nilpotent and
$\mathfrak{X}$-Soluble $\sigma_{\mathfrak{I}}$-Pairs}

\

We denote by ${\mathfrak{N}}_{\sigma_{\mathfrak{I}}}$ (respectively, by
${\mathfrak{S}}_{\sigma_{\mathfrak{I}}}$)
the class of all $\sigma_{\mathfrak{I}}$-nilpotent
(respectively, $\sigma_{\mathfrak{I}}$-soluble) groups;
${\mathfrak{N}}_{\sigma}$ (respectively,
${\mathfrak{S}}_{\sigma}$) is the class of all $\sigma$-nilpotent
(respectively, $\sigma$-soluble) groups;
and ${\mathfrak{N}}$ and ${\mathfrak{S}}$
 are the classes of all nilpotent and soluble groups,
respectively.

{\bf Definition 3.1.} (i) If
$\Sigma = \{\sigma ^{j}_{\frak{I}_{j}} \mid j\in J \}$ is the set of all
$\sigma _{\frak{I}}$-pairs such that ${\frak{X}}\subseteq
{\frak{N}}_{\sigma ^{j}_{\frak{I}_{j}}}$ (respectively,
${\frak{X}}\subseteq
{\frak{S}}_{\sigma ^{j}_{\frak{I}_{j}}}$) for all $j\in J$,
then we write
$\Sigma _{n, \frak{I}}(\mathfrak{X})$ (respectively,
$\Sigma _{s, \frak{I}}(\mathfrak{X})$)
to denote the $\sigma _{\frak{I}}$-pair $\bigcap _{j\in J}\sigma ^{j}_{\frak{I}_{j}}$.

(ii) If
$\Sigma ^{*}= \{\sigma ^{j} \mid j\in J \}$ is the set of all partitions of 
$\Bbb{P}$
such that ${\frak{X}}\subseteq
{\frak{N}}_{\sigma ^{j}}$ (respectively,
${\frak{X}}\subseteq
{\frak{S}}_{\sigma ^{j}}$) for all $j\in J$,
then we write $\Sigma _{n}(\mathfrak{X})$ (respectively,
$\Sigma _{s}(\mathfrak{X})$)
to denote the partition $\bigcap _{j\in J}\sigma ^{j}$ of $\Bbb{P}$.

According to Proposition 2.7(iii),
$\Sigma _{n, \frak{I}}(\mathfrak{X})\in \Sigma $ (respectively,
$\Sigma _{s, \frak{I}}(\mathfrak{X})\in \Sigma)$
and $\Sigma _{n, \frak{I}}(\mathfrak{X})$ (respectively,
$\Sigma _{s, \frak{I}}(\mathfrak{X})$) is the
smallest (with respect to $\leq $) element in $\Sigma$.

According to Proposition 2.8(iii),
$\Sigma _{n}(\mathfrak{X})\in \Sigma  ^{*}$ (respectively,
$\Sigma _{s}(\mathfrak{X})\in \Sigma ^{*})$
and $\Sigma _{n}(\mathfrak{X})$ (respectively,
$\Sigma _{s}(\mathfrak{X})$)  is the
smallest  element in $\Sigma ^{*}$.

{\bf Definition 3.2.} (i) We say that
$\Sigma _{n, \frak{I}}(\mathfrak{X})$ is an
\emph{$\mathfrak{X}$-nilpotent}  and
$\Sigma _{s, \frak{I}}(\mathfrak{X})$ is an \emph{$\mathfrak{X}$-soluble}
$\sigma _{\frak{I}}$-pairs.

(ii) We say that $\Sigma _{n}(\mathfrak{X})$ is an
\emph{$\mathfrak{X}$-nilpotent} and
$\Sigma _{s}(\mathfrak{X})$ is an \emph{$\mathfrak{X}$-soluble} partitions
of $\Bbb{P}$.

It is evident that
$\Sigma _{n, \frak{I}}(\emptyset)=\sigma ^{1}=\Sigma _{s, \frak{I}}(\emptyset)$
and $\Sigma _{n}(\emptyset)=\sigma ^{1}=\Sigma _{s}(\emptyset)$.

If $\mathfrak{X}=\{G\}$, we write
$\Sigma _{n, \frak{I}}(G)$, $\Sigma _{s, \frak{I}}(G)$, $\Sigma _{n}(G)$,
and $\Sigma _{s}(G)$.

Our next goal is to provide an answer to the second part of Problem 1.7.

If $G \notin {\mathfrak{N}}_{\sigma_{\frak{I}}}$, but every
 proper subgroup of $G$ belongs to ${\mathfrak{N}}_{\sigma_{\frak{I}}}$,
 then $G$ is called an \emph{${\mathfrak{N}}_{\sigma_{\frak{I}}}$-critical}
 group or a \emph{minimal non-$\sigma_{\frak{I}}$-nilpotent} group. If $G$
 is not nilpotent, but every proper subgroup of $G$ is nilpotent, then $G$
 is
 called a \emph{Schmidt group}.

{\bf Lemma 3.3.} {\sl If a group $G$ is not $\sigma_{\mathfrak{I}}$-nilpotent
and  all its proper sections are $\sigma_{\mathfrak{I}}$-nilpotent, then $G$
 is either a Schmidt group or a non-abelian simple minimal non-$\mathfrak{I}$-group.}

{\bf Proof.}
Let $\sigma = \{\sigma_i \mid i \in I\}$. Clearly, $G$ is not a
 $\sigma_{\mathfrak{I}}$-primary group; therefore, $G \notin \mathfrak{I}$,
 and $G$ is not a $\sigma_i$-group for any $i \neq 0$.

First, suppose that $G$ is a $\sigma_0$-group. Then $G$ is a non-abelian
 simple minimal non-$\mathfrak{I}$-groups since every proper subgroup of
 $G$ is $\sigma_{\mathfrak{I}}$-nilpotent and the class $\mathfrak{I}$ is complete.

Now, suppose that $G$ is not a $\sigma_0$-group; thus, $G$
 is not a $\sigma_i$-group for any $i \in I$. In view of
 Remark 1.4, a group is $\sigma$-nilpotent if and only if
 it is $\sigma_i$-decomposable for all $i \in I$. Consequently,
 for some $i$, $G$ is a minimal non-$\sigma_i$-decomposable group
 and therefore $G$ is a Schmidt group, according to the main result in \cite{belon}.

The lemma is proved.

{\bf Lemma 3.4 } \cite[III, 5.2]{hupp}.
 {\sl If $G$ is a Schmidt group, then 
$G=P\rtimes Q$, where $P=G^{\mathfrak{N}}=G'$ is
 a Sylow $p$-subgroup of $G$, and $Q$ is a cyclic 
Sylow $q$-subgroup of $G$ for some distinct primes $p$ and $q$. }

{\bf Definition 3.5.} Let ${\cal X}$ be a collection of groups,
 and let $p$ and $q$ be prime numbers. We say that $p$ and $q$ are
 \emph{${\cal X}$-connected} if there exist groups
 $X_{k_{1}}, \ldots , X_{k_{t}}$ in  ${\cal X}$ such that $p\in \pi (X_{k_{1}})$, $q\in \pi (X_{k_{t}})$,
 and $\pi (X_{k_{j-1}})\cap \pi (X_{k_{j}})\ne \emptyset$ for all $j=2, \ldots, t$.

{\bf Definition 3.6.} Let $\mathfrak{X}$ be a collection of groups.
 We define the classes of groups ${\cal S}={\cal S}(\mathfrak{X})$, 
${\cal S}^{*}={\cal S}^{*}(\mathfrak{X})$, and
 ${\cal S}^{0}={\cal S}^{0}(\mathfrak{X})$ as follows:

(i) $A\in {\cal S}$ if and only if $A$ is a Schmidt
 group and there exists a group $G\in \mathfrak{X}$ and a section $H/K$ of $G$
 such that $A\simeq H/K$;

(ii) $A\in {\cal S}^{*}$ if and only if $A$ is a non-abelian simple group and
 there exists a group $G\in \mathfrak{X}$ and a section $H/K$ of $G$ such that
 $A\simeq H/K$;

(iii) $A\in {\cal S}^{0}$ if and only if $A\in {\cal S}$, where $\pi (A)=\{p, q\}$,
 and the numbers $p$ and $2$ are ${\cal S}$-connected.

 If $\mathfrak{X}=\{G\}$, we
 write $\mathcal{S}(G)$ (respectively, $\mathcal{S}^{*}(G)$, $\mathcal{S}^{0}(G)$).

It is evident that if a class of groups $\mathfrak{X}$ is nilpotent (or, respectively,
 soluble), then
${\cal S}(\emptyset)=\emptyset$ (or, respectively, ${\cal S}^{*}(\emptyset)=\emptyset$).

In particular,
${\cal S}(\emptyset)=\emptyset={\cal S}^{*}(\emptyset)={\cal S}^{0}(\emptyset).$

{\bf Definition 3.7.} For an arbitrary collection of Schmidt groups
${\cal S}=\{A_{k} \mid k\in K\}$ and an arbitrary collection
of non-abelian simple groups ${\cal S}^{*}$, we define:

(i) the  partition
$$\sigma_{{\cal S}^{0}, {\cal S}^{*}}=\{\sigma _{i} \mid i\in I=\{0\}\cup I\}$$
 of 
$\mathbb{P}$,
where $\sigma _{0}=\pi ({\cal S}^{0} \cup {\cal S}^{*})$, and  any  primes
 $p\ne q$  belong to $\sigma _{i}$, for some $i$, if and only if $p$
 and $q$ are $S$-connected;

(ii) the  partition $$\sigma_{{\cal S}^{*}}=\{\sigma _{j} \mid j\in J=\{0\}\cup J\}$$ of
 $ \mathbb{P}$,
where $\sigma _{0}=\pi ({\cal S}^{*})$ and $\sigma _{j}=\{p\}$ for all $j\ne 0$;

(iii) the  partition $$\sigma_{{\cal S}}=\{\sigma _{k} \mid k\in K\}$$  
of 
$\mathbb{P}$,
where  any    primes
 $p\ne q$  belong to $\sigma _{i}$, for some $i$, if and only if $p$
 and $q$ are $S$-connected.

 (iv) the complete class of groups ${\frak{I}}_{{\cal S}^{*}}$, which
coincides with the intersection of all complete classes of groups
containing ${\cal S}^{*}$;

(v) the complete class of groups ${\frak{I}}_{{\cal S}^{0}, {\cal S}^{*}}$, which
coincides with the intersection of all complete classes of groups
containing ${\cal S}^{0}\cup {\cal S}^{*}$.

If $A=A_{p}\rtimes A_{q}$ is a Schmidt group, then we say that
$A$ is of type $(p, q)$.

{\bf Lemma 3.8} \cite[Proposition 2.4]{2026}. {\sl The class
${\frak{N}}_{\sigma _{\frak{I}}}$ is closed under taking
subgroups, homomorphic images, and direct products.}

The following two useful lemmas are self-evident.

{\bf Lemma 3.9.} {\sl Let $\mathfrak{X}$ be a collection of groups that is not soluble.
 Let
${\cal S}={\cal S}(\mathfrak{X})$, ${\cal S}^{*}={\cal S}^{*}(\mathfrak{X})$, and
${\cal S}^{0}={\cal S}^{0}(\mathfrak{X})$.
Then $\sigma_{{\cal S}^{0},
{\cal S}^{*}}$, ${\frak{I}}_{{\cal S}^{0}, {\cal S}^{*}}$ and $\sigma_ {{\cal S}^{*}}$,
${\frak{I}}_{{\cal S}^{*}}$ form $\sigma _{\frak{I}}$-pairs.}

{\bf Lemma 3.10.} {\sl If a
Schmidt group $A$ is $\sigma_{\frak{I}}$-nilpotent,
then $A$ is $\sigma_{\frak{I}}$-primary.}

Now, we can  provide an answer to the second part of Problem 1.7.

{\bf Theorem 3.11.} {\sl Let $\mathfrak{X}$ be a non-soluble collection  
of groups, and let
 ${\cal S}^{0} ={\cal S}^{0}(\mathfrak{X})$ and
 ${\cal S}^{*} ={\cal S}^{*}(\mathfrak{X})$. Let $\sigma ^{*}=\sigma_{{\cal S}^{0}, 
 {\cal S}^{*}}$, and ${\frak{I}}^{*}=\frak{I}_{{\cal S}^{0}, {\cal S}^{*}}$.}

(i) {\sl If the collection of groups $\mathfrak{X}$ is $\sigma _{\frak{I}}$-nilpotent,
 then $\sigma ^{*}_{{\frak{I}}^{*}} \leq \sigma _{\frak{I}}$.}

(ii) {\sl The collection of groups $\mathfrak{X}$ is $\sigma
 ^{*}_{{\frak{I}}^{*}}$-nilpotent.}

(iii) {\sl $\Sigma _{n, {\frak{I}}}(\mathfrak{X} ) = \sigma ^{*}_{{\frak{I}}^{*}} = \Sigma _{n, \frak{I}}({\cal S}^{0}\cup {\cal S}^{*})$.}

{\bf Proof.} (i) Let $\sigma = \{\sigma_{i} \mid i\in I \}$
 and $\sigma ^{*}= \{\sigma_{j}^{*} \mid j\in J =\{0\}\cup J\}$.

First, we show that ${\frak{I}}^{*} \subseteq {\frak{I}}$.

 By Lemma 3.8,
 every group $G\in {\cal S}^{0}\cup {\cal S}^{*}$ is $\sigma _{\frak{I}}$-nilpotent,
 and therefore, by Lemma 3.10, it is $\sigma _{\frak{I}}$-primary. Consequently, $G$
 is a $\sigma_{i}$-group for some $i$. If $G\in {\cal S}^{*}$,
then $2\in \pi (G)$; therefore,
$G$ is a $\sigma_{0}$-group, and consequently, $G\in {\frak{I}}$. Thus,
${\cal S}^{*}\subseteq \frak{I}$.

Now suppose that $G=G_{p}\rtimes G_{q}$ is a Schmidt group in ${\cal S}^{0}$. Then
$p$ and $2$ are ${\cal S}$-connected; consequently,
$G$ is a
solvable $\sigma_{0}$-group, and thus $G\in {\frak{I}}$. Therefore,
${\cal S}^{0}\subseteq {\frak{I}}$, which implies that
 $${\frak{I}} ^{*}=\frak{I}_{{\cal S}^{0}, {\cal S}^{*}}=
 Compl({\cal S}^{0} \cup, {\cal S}^{*}) \subseteq {\frak{I}}.$$

Next, we show that for each $j\in J\setminus \{0\}$, there exists an $r\in
I$ such that $\sigma_{j}^{*}\subseteq \sigma_{r}$. If
$|\sigma_{j}^{*}|=1$, this is obvious. Now let
$p, q \in \sigma_{j}^{*}$, where $p\ne q$. Then
there exist groups $A_{k_{1}}, \ldots , A_{k_{t}}$ in $\cal {S}$ such that
$p\in \pi (A_{k_{1}})$, $q\in \pi (A_{k_{t}})$, and
$\pi (A_{k_{j-1}})\cap \pi (A_{k_{j}})\ne \emptyset$ for $j=2, \ldots, t$.
 Since $A_{k_{1}}$ and $A_{k_{2}}$ are $\sigma_{\mathfrak{I}}$-nilpotent,
Lemma 3.10 implies that
there exist $r$ and $s$
such that $\pi(A_{k_{1}}) \subseteq \sigma_{r}$ and
$\pi(A_{k_{2}}) \subseteq \sigma_{s}$, where
$\pi(A_{k_{1}}) \cap \pi(A_{k_{2}}) \neq \emptyset$.
It follows that
$\sigma_{r} \cap \sigma_{s} \neq \emptyset$ for $r \neq s$. Consequently,
 $r=s$, and therefore
$\pi(A_{k_{1}}) \cup \pi(A_{k_{2}}) \subseteq \sigma_{r}$. Similarly,
$\pi(A_{k_{l}}) \subseteq \sigma_{r}$ for all $l=3, \ldots, t$.
Thus, $p, q \in \sigma_{r}$, which implies $\sigma_{j}^{*} \subseteq \sigma_{r}$.
Consequently,
$\sigma_{\mathfrak{I}^{*}}^{*} \leq
\sigma_{\mathfrak{I}}$.

(ii) Suppose that some section of some
group $G \in \mathfrak{X}$ is not
$\sigma_{\mathfrak{I}^{*}}^{*}$-nilpotent,  and let   among all such sections,
  $H/K$ has the smallest possible order.
Then $A$ is either a non-abelian simple group, or
$A=A_{p} \rtimes A_{q}$ is a Schmidt subgroup of $H/K$ by Lemma 3.3, and $A$ is not 
$\sigma_{\mathfrak{I}^{*}}^{*}$-primary.
 But in the former  case,
$A \in \mathcal{S}^{*} \subseteq \mathfrak{I}^{*}$ and so $A$ is
 $\sigma_{\mathfrak{I}^{*}}^{*}$-primary.

 Consequently,
$A=A_{p}\rtimes A_{q}$ is a Schmidt group.  
 Moreover, $A\in {\cal S}$ and so $p$ and $q$ 
are $\mathcal{S}$-connected. Hence for  some
$j\in J$, we have $\{p, q\}\subseteq \sigma_{j}^{*}$
by the definition of the
partition $\sigma_{\mathcal{S}^{0}, \mathcal{S}^{*}}$.  If  $j=0$, 
then $A$ is a soluble $\sigma_{0}^{*}$-group and,
therefore, $A\in \mathfrak{I}^{*}$, which leads to a contradiction. 
Consequently,  $j\ne 0$ and so  
$A$ is $\sigma_{\mathfrak{I}^{*}}^{*}$-primary,   a contradiction.
Thus, we have (ii).

(iii) From Proposition 2.7 and Part (i), it follows that
$$ \sigma_{\mathfrak{I}^{*}}^{*} \leq
\Sigma_{n, \mathfrak{I}}(\mathfrak{X}).$$
On the other hand, from Part (ii), it follows that
$$\Sigma_{n, \mathfrak{I}}(\mathfrak{X})\leq \sigma_{\mathfrak{I}^{*}}^{*}.$$
Therefore, 
$$\Sigma_{n, \mathfrak{I}}(\mathfrak{X})=\sigma_{\mathfrak{I}^{*}}^{*}.$$
Finally, we note that
$$\mathcal{S}^{0}=\mathcal{S}^{0}(\mathfrak{X})
=\mathcal{S}^{0}(\mathcal{S}^{0}\cup \mathcal{S}^{*})$$ and
$$\mathcal{S}^{*}=\mathcal{S}^{*}(\mathfrak{X})
=\mathcal{S}^{*}(\mathcal{S}^{0}\cup \mathcal{S}^{*}),$$
so we have (iii).

The theorem is proved.

The following two theorems can be proved analogously to Theorem 3.11.

 {\bf Theorem  3.12.}  {\sl Let $\mathfrak{X}$ be a soluble  non-nilpotent
collection of groups, and let ${\cal S} = {\cal S}(\mathfrak{X})$.
Let $\sigma^{*} = \sigma_{{\cal S}}$.
}

(i) {\sl  If the collection $\mathfrak{X}$ is $\sigma$-nilpotent, then
$\sigma^{*} \leq \sigma$.

}

(ii) {\sl The collection $\mathfrak{X}$ is $\sigma^{*}$-nilpotent.}

(iii)
$\Sigma _{n}(\mathfrak{X})  =\sigma ^{*}= \Sigma _{n}({\cal S})$.

{\bf Theorem 3.13.} {\sl Assume that  a 
 collection of groups $\mathfrak{X}$ is not soluble, and let
${\cal S}^{*} ={\cal S}^{*}(\mathfrak{X})$. 
Let  $\sigma ^{*}=\sigma_{{\cal S}^{*}}$ and
${\frak{I}}^{*}=\frak{I}_{{\cal S}^{*}}$. }

(i) {\sl If the collection $\mathfrak{X}$ is $\sigma _{\frak{I}}$-soluble,
then
$\sigma ^{*}_{{\frak{I}}^{*}} \leq \sigma _{\frak{I}}$.
}

(ii) {\sl The collection $\mathfrak{X}$ is
$\sigma ^{*}_{{\frak{I}}^{*}}$-soluble.}

(iii)
$\Sigma _{s, {\frak{I}}}(\mathfrak{X})
=\sigma ^{*}_{{\frak{I}}^{*}}= \Sigma _{s, \frak{I}}({\cal S}^{*})$.

The following lemma is proved by direct verification.

{\bf Lemma 3.14}. Let $\mathfrak{X}$ be a collection of groups,
and let $Compl (\mathfrak{X})$
be the intersection of all complete classes of groups containing $\mathfrak{X}$.
Then $A\in Compl (\mathfrak{X})$ if and only if
every composition factor of $A$
is isomorphic to some section $H/K$ of some group $B\in \mathfrak{X}$.

Now, as an illustration of Theorems 3.11 and 3.13,
 let us consider the following examples.

{\bf Example 3.15.} Let $A=C_{13}\rtimes C_{2}$ and $B=C_{29}\rtimes C_{7}$ be
non-abelian groups of orders $26$ and $203$, respectively, and let
$C=C_{11} \wr A_{6}= K\rtimes A_{6}$, where $K$ is the base group
of the regular wreath product $C$ and $A_{6}$ is the alternating group of degree 6.

Let
 $\frak{X}= \{A, B, C\}$, and
let ${\cal S} ={\cal S}(\mathfrak{X})$, ${\cal S}^{0} ={\cal S}^{0}(\mathfrak{X})$, and
${\cal S}^{*} ={\cal S}^{*}(\mathfrak{X})$.

Every group in ${\cal S}^{*}$ is isomorphic to either $A_{5}$ or $A_{6}$. Therefore,
$\pi ({\cal S}^{*})=\{2, 3, 5\}$. Note also that $K$ is an elementary abelian $11$-group
and
$C_{G}(K) \leq K$; therefore, the group $K \times C_p$ is not $11$-nilpotent
for each subgroup $C_p$ of prime order $p$ in $A_6$. Consequently,
$C$ contains a Schmidt subgroup of type $(11, p)$, in accordance with
 \cite[IV, 5.4]{hupp}. Thus,
$\{(3, 2), (2, 3), (5, 2), (11, 2), (11, 3), (11, 5)\}$ is
the set of all types of Schmidt groups in $\mathcal{S}(C)$, and
$\{(3, 2), (2, 3), (5, 2), (11, 2), (11, 3), (11, 5), (13, 2), (29, 7)\}$ is
the set of all types of Schmidt groups in $\mathcal{S}$.
Therefore, every Schmidt group
in the set $\mathcal{S}^0$ is of exactly one of the following types:
$\{(3, 2), (2, 3), (5, 2), (11, 2), (11, 3), (11, 5), (13, 2)\}$.

 Thus:

 for the partition
 $$\sigma_{{\cal S}^{0}, {\cal S}^{*}}=\{\sigma _{i} \mid i\in I=\{0, 1\}\cup I\}$$
 of  $\mathbb{P}$ we have
$\sigma _{0}=\pi ({\cal S}^{0} \cup {\cal S}^{*})=\{2, 3, 5, 11, 13\}$,
 $\sigma _{1}=\{7, 29\}$, and $\sigma _{i}=\{p\}$, where $p$ is a prime number,
for all $i\ne 0, 1$;

for the partition $$\sigma_{{\cal S}^{*}}=\{\sigma _{j} \mid j\in J=\{0\}\cup J\}$$ of
 $\mathbb{P}$ we have
$\sigma _{0}=\pi ( {\cal S}^{*})=\{2, 3, 5\}$ and
 $\sigma _{j}=\{p\}$, where $p$ is a prime number, for all $j\ne 0$;

for the partition $$\sigma_{{\cal S}}=\{\sigma _{k} \mid k\in K=\{0, 1\}\cup K\}$$ of 
 $\mathbb{P}$ we have
$\sigma _{0}=\{ 2, 3, 5, 11, 13\}$, $\sigma _{1}=\{7, 29\}$, and $\sigma _{k}=\{p\}$,
where $p$ is a prime number, for all $k\ne 0, 1$.

 Moreover, in view of Lemma 3.14,

for the complete class of groups $${\frak{I}}_{{\cal S}^{0}, {\cal S}^{*}}=
Compl({\cal S}^{0}\cup {\cal S}^{*})$$ we have:
$A\in {\frak{I}}_{{\cal S}^{0}, {\cal S}^{*}}$ if and only if
every composition factor of the group $A$
is isomorphic to exactly one of the following simple groups: $A_{5}$, $A_{6}$,
$C_{2}$, $C_{3}$, $C_{5}$, $C_{11}$, $C_{13}$;

for the complete class of groups $${\frak{I}}_{{\cal S}^{*}}=
Compl ({\cal S}^{*})$$ we have:
$A\in {\frak{I}}_{{\cal S}^{*}}$ if and only if
every composition factor of the group $A$
is isomorphic to exactly one of the following simple groups: $A_{5}$, $A_{6}$,
$C_{2}$, $C_{3}$, $C_{5}$.

Now, we can determine
 $\Sigma _{n, \frak{I}}(\frak{X})$ and $\Sigma _{s, {\frak{I}}}(\mathfrak{X})$.

(i) By Theorem 1.11, we have
$$\Sigma _{n, \frak{I}}(\frak{X})=\sigma ^{*}_{{\frak{I}}^{*}},$$
where the partition $\sigma ^{*}=\sigma_{{\cal S}^{0}, {\cal S}^{*}}$ and
 the complete class ${\frak{I}}^{*}=\frak{I}_{{\cal S}^{0}, {\cal S}^{*}}$ are as described above.

(ii) By Theorem 1.13, we have
$$\Sigma _{s, {\frak{I}}}(\mathfrak{X})
=\sigma ^{**}_{{\frak{I}}^{**}},$$
where the partition $\sigma ^{**}=\sigma_{{\cal S}^{*}}$ and
 the complete class ${\frak{I}}^{**}={\frak{I}}_{{\cal S}^{*}}$ are as described above.

\

\section{$(G, A)$-subnormal $\sigma_{\frak{I}}$-pair}

\

{\bf Definition 4.1.} (i) Let $A$ be a subgroup of $G$, and let
$\{\sigma ^{j}_{\frak{I}_{j}} \mid j\in J \}$ be the set of all
$\sigma _{\frak{I}}$-pairs such that
$A$ is $\sigma ^{j}_{\frak{I}_{j}}$-subnormal in $G$ for all
$j\in J $. Then we denote by $\Sigma _{sn, \frak{I}}(G, A)$ the
$\sigma _{\frak{I}}$-pair
$\bigcap_{j\in J} \sigma ^{j}_{\frak{I}_{j}} $.

(ii) Let $A$ be a subgroup of $G$, and let
$ \{\sigma ^{j} \mid j\in J \}$ be the set of all partitions of 
$\Bbb{P}$ such that
$A$ is $\sigma ^{j}$-subnormal in $G$ for all
$ j\in J $. Then we denote by $\Sigma _{sn}(G, A)$ the
partition $\bigcap_{j\in J} \sigma ^{j} $ of  $\Bbb{P}$.

Proposition 2.7(ii)(iv) provides an answer to the first part of Problem 1.8.

Now we provide a partial answer to the second part of Problem 1.8.

The following lemma is proved by direct verification.

 {\bf Lemma 4.2.} {\sl
A proper subgroup $A$ of a group $G$ is a maximal $\sigma_{\mathfrak{I}}$-subnormal
 subgroup of $G$ if and only if either
$G/A_G = G/A$ is a non-$\sigma_{\mathfrak{I}}$-primary simple group, or
$A$ is a maximal subgroup of $G$ and $G/A_G$ is a $\sigma_{\mathfrak{I}}$-primary group. }

{\bf Definition 4.3.}
We say that $$A = A_0 < A_1 < \cdots < A_{t-1} < A_t = G$$ is a
\emph{maximal $\sigma_{\mathfrak{I}}$-subnormal $(G, A)$-chain of a group $G$} if
$A_i$ is a maximal
$\sigma_{\mathfrak{I}}$-subnormal subgroup of $A_{i+1}$
for all $i = 0, 1, \ldots, t-1$.

In view of Lemma 4.2, every maximal
$\sigma_{\mathfrak{I}}$-subnormal $(G, A)$-chain is a generalized
maximal $(G, A)$-chain of $G$ in the sense of the following definition.

{\bf Definition 4.4.} (i) If
$$ {\cal A}: A=A_{0} < A_{1} < \ldots < A_{n-1} < A_{n}=G ,$$
where $A_{i}$ is either a maximal subgroup or a maximal normal subgroup
of $A_{i+1}$ for all $i=1, \ldots , n-1$,
then we say that ${\cal A}$ is a \emph{generalized maximal $(G, A)$-chain}
of the group $G$.

(ii) For any generalized maximal $(G, A)$-chain
$${\cal A}: A=A_{0} < A_{1} < \cdots < A_{t-1} \leq A_{t}=G,$$ we denote
by $N(\cal A)$ the set
$\{ A_{i}/(A_{i-1})_{A_{i}} \mid A_{i} \ne (A_{i-1})_{A_{i}}\}$, and we use
$\Sigma_{n, \frak{I}}(\cal A)$
to denote the
$\sigma _\frak{I}$-pair $\Sigma_{n, \frak{I}}(N(\cal A))$.

{\bf Theorem 4.5.} {\sl Let $A$ be a subgroup of $G$, and let
$\sigma_{\frak{I}}= \Sigma _{sn, \mathfrak{I}}(G, A)$.
Let $\{{\cal A}^{i}\mid i \in I\}$ be the set of all generalized maximal
$(G, A)$-chains
of  $G$. Then $$\sigma_{\frak{I}}=\sigma ^{*} _{\frak{I}^{*}}: =
\bigcap _{i\in I}\Sigma_{n,
\frak{I}}({\cal A}^{i}).$$}

{\bf Proof.} If $A$ is subnormal in $G$, then
 $\Sigma_{sn, \mathfrak{I}}(G, A) = \sigma^1$. On the other hand,
 in this case, one of the generalized maximal
 $(G, A)$-chains of
 $G$ takes the form $${\cal A}: A=A_{0} \triangleleft
  A_{1} \triangleleft  \cdots \triangleleft  A_{t-1} \triangleleft 
 A_{t}=G$$ and, therefore, $N({\cal A}) = \emptyset$.
 This implies that $\Sigma_{n, \mathfrak{I}}(N({\cal A})) = \sigma^1$,
 and consequently,
 $$\sigma^*_{\mathfrak{I}^*} = \bigcap_{i \in I} \Sigma_{n,
 \mathfrak{I}}({\cal A}^i) = \sigma^1 = \Sigma_{sn, \mathfrak{I}}(G, A).$$

Now, suppose that $A$ is not subnormal in $G$. Let $k \in I$,  let 
  $${\cal A}^k: A=A_{k_0} < A_{k_1} < \ldots < A_{k_{t(k)-1}} < A_{k_{t(k)}}=G$$
and 
 $\sigma^k_{\mathfrak{I}^k} = \Sigma_{n, \mathfrak{I}}({\cal A}^k)$.
 Let
$A_{k_i} \neq (A_{k_{i-1}})_{A_{k_i}}$, so that
$A_{k_i} / (A_{k_{i-1}})_{A_{k_i}} \in N(\mathcal{A}^k)$.
It follows that $A_{k_i} / (A_{k_{i-1}})_{A_{k_i}}$ is
$\sigma^k_{\mathfrak{I}^k}$-nilpotent; consequently, $A$ is
$\sigma^k_{\mathfrak{I}^k}$-subnormal in $G$ by Lemmas 2.5 and 2.6(4).
Thus, $\sigma_{\mathfrak{I}} \leq \sigma^k_{\mathfrak{I}^k}$,
and therefore $\sigma_{\mathfrak{I}} \leq \sigma^*_{\mathfrak{I}^*}$.

Now, let us show that $\sigma^*_{\mathfrak{I}^*} \leq \sigma_{\mathfrak{I}}$.
Let
$$\mathcal{A}: A = A_0 < A_1 < \cdots < A_{r-1} < A_r = G$$
be an arbitrary maximal $\sigma_{\mathfrak{I}}$-subnormal $(G, A)$-chain of $G$.
Then $\mathcal{A}$ is a generalized maximal
$(G, A)$-chain of $G$ by Lemma 4.2; therefore, for some $i$,
we have $\mathcal{A} = \mathcal{A}^i$.

Suppose that for some $j$, $A_j \neq (A_{j-1})_{A_j}$.
Then, in view of Lemma 4.2,
this factor is $\sigma_{\mathfrak{I}}$-primary, and therefore it is
$\sigma_{\mathfrak{I}}$-nilpotent. Hence, 
$$\sigma ^{*}_{\mathfrak{I}^{*}}\leq \Sigma_{n, \frak{I}}({\cal A}^{i})=
\Sigma_{n, \frak{I}}({\cal A})\leq \sigma _{\frak{I}}.$$
Thus, $\sigma_{\mathfrak{I}} =\sigma ^{*}_{\mathfrak{I}^{*}}.$

The theorem has been proven.

In view of Theorem 3.11(iii), we have:

{\bf Corollary 4.6.} {\sl Let $A$ be a subgroup of $G$, and let
$\sigma_{\frak{I}}= \Sigma _{sn, \mathfrak{I}}(G, A)$.
Let $\{{\cal A}^{i}\mid i \in I\}$ be the set of all generalized
maximal $(G, A)$-chains in
$G$, and let ${\cal U}= \bigcup _{i\in I} S^{0}({\cal A}^{i})\cup S^{*}({\cal A}^{i})$. 
Then $$\sigma_{\frak{I}}=\bigcap _{i\in I}\Sigma_{n, \frak{I}}({\cal U}).$$}

{\bf Theorem 4.7.} {\sl Let $A$ be a subgroup of $G$, and let
$\sigma= \Sigma _{sn}(G, A)$.
Let $\{{\cal A}^{i}\mid i \in I\}$ be the set of all generalized maximal
$(G, A)$-chains
of the group $G$. Then $$\sigma=\bigcap _{i\in I}\Sigma_{n}({\cal A}^{i}).$$}

{\bf Proof.} See the proof of Theorem 4.5.

\

\section{Concluding remarks, examples, and open questions}

\

1. In fact, the study of $\sigma_{\frak{I}}$-properties of a group was
 initiated by the well-known paper of Kegel \cite{500}, which described
 some interesting applications of
 $K$-$\frak{F}$-subnormal subgroups
 in the case where $\frak{F}$ is a complete class of groups,
 as well as by the paper \cite{1}, which established
 a $\sigma$-analogue of the Deskins-Kegel's theory \cite{keg, desk}
 concerning Sylow permutable subgroups.

2. The following observation is useful for calculating $\Sigma _{sn, \frak{I}}(G, A)$.

{\bf Lemma 5.1.} {\sl If $A\leq E\leq G$, where $E$ is subnormal in $G$, then
$$\Sigma _{sn, \frak{I}}(G, A)=\Sigma _{sn, \frak{I}}(E, A).$$ }

{\bf Proof.} Let $\sigma _{\frak{I}}=\Sigma _{sn, \frak{I}}(G, A)$
 and $\sigma^{*} _{\frak{I}^{*}}=\Sigma _{sn, \frak{I}}(E, A)$.

Since $A$ is $\sigma _{\frak{I}}$-subnormal in $G$, it follows
 from Lemma 2.6(3) that $A$ is $\sigma _{\frak{I}}$-subnormal in $E$;
 therefore, $\sigma^{*} _{\frak{I}^{*}}\leq \sigma _{\frak{I}}$ by
 the definition of $\sigma^{*} _{\frak{I}^{*}}$. On the other hand,
since $A$ is $\sigma^{*} _{\frak{I}^{*}}$-subnormal in $E$, it follows that $A$ is
$\sigma^{*} _{\frak{I}^{*}}$-subnormal
in $G$ by Lemma 2.6(4); furthermore, since every subnormal subgroup is
$\sigma^{*} _{\frak{I}^{*}}$-subnormal, we have $\sigma _{\frak{I}}\leq
\sigma^{*} _{\frak{I}^{*}}$.

The lemma is proved.

3. As an illustration of Theorem 4.5, let us consider the following example.

{\bf Example 5.2.} Let $U=A_{5} \wr A_{6}= K\rtimes A_{6}$, where $K$ is
 the base group of the regular wreath product $U$. Let $C_{13}\rtimes C_{2}$ and $C_{29}\rtimes C_{7}$ be
non-abelian groups of orders $26$ and $203$, respectively, and let
$G=(C_{13}\rtimes C_{2}) \times (C_{29}\rtimes C_{7})\times U$.
Let $K=K_{1}\times \cdots \times K_{360}$, where $K_{i}$ is the $i$-th copy of
 $A_{5}$ in $K$.

(i) Let $A= C_{5}$, where $C_{5}$ is a
subgroup of order $5$ in $K_{1}$.
Our first goal is to describe $\Sigma _{sn, \frak{I}}(G, A)$. However, in view of Lemma 5.1,
to do this, we only need to describe
$\sigma _{\frak{I}}:=\Sigma _{sn, \frak{I}}(K_{1}, A)$. Let ${\cal A}: A < V_{1} < K_{1}$ be an arbitrary generalized maximal $(K_{1}, A)$-chain of the group $K_{1}$.
Then $A \trianglelefteq V_{1}$, $|V_{1}|=10$, and $(V_{1})_{K_{1}}=1$. Consequently,
$N({\cal A})=\{K_{1}/(V_{1})_{K_{1}}\}$, where
$K_{1}/(V_{1})_{K_{1}} \simeq K_{1} \simeq A_{5}$.

Thus, by Theorem 4.5,
$\sigma _{\frak{I}}=\Sigma _{n, {\mathfrak{I}}}(A_{5})$ and
$\sigma =\{\sigma _{i} \mid i \in I=\{0\} \cup I\}$, where $\sigma _{0}=\{2, 3, 5\}$,
$\sigma _{i}=\{p\}$ for all $i \neq 0$, and $\frak{I}$ is the class of all groups $B$
such that every composition factor of $B$ is isomorphic to one of the following simple groups:
$A_{5}$, $C_{2}$, $C_{3}$, $C_{5}$ (see Example 3.15).

(ii) Now let $V=(C_{13} \rtimes C_{2}) \times (C_{29} \rtimes C_{7})$ and
$\sigma _{\frak{I}}:=\Sigma _{sn, \frak{I}}(V, A)$, where $A= C_{2} \times C_{7}$.

First, consider a generalized maximal $(V, A)$-chain ${\cal A}^{1}: A < V_{1} < V$
in $V$, where
$V_{1}=C_{29}A=(C_{29} \rtimes C_{7}) \times C_{2}$. It is clear that
$A$ is not normal in $V_{1}$ and $V_{1}$ is not normal in $V$;
therefore, $N({\cal A}^{1})=
\{V_{1}/A_{V_{1}}, V/(V_{1})_{V}\}$, where
$V_{1}/A_{V_{1}}=V_{1}/C_{2}\simeq C_{29}\rtimes C_{7}$ and
$V/(V_{1})_{V}=V/C_{29}\simeq C_{13}\rtimes C_{2}$.

Similarly, if ${\cal A}^{2}: A < V_{2} < V$, where
$V_{2}=C_{13}A=(C_{13}\rtimes C_{2})\times C_{7}$, then
$N({\cal A}^{2})=
\{V_{2}/A_{V_{2}}, V/(V_{2})_{V}\}$, where
$V_{2}/A_{V_{2}}\simeq C_{13}\rtimes C_{2}$ and
$V/(V_{2})_{V}\simeq C_{29}\rtimes C_{7}$. Consequently, in view of Theorem 4.5 and Lemma 5.1,
$$\Sigma _{sn, \frak{I}}(G, A)=\Sigma _{sn, \frak{I}}(V, A)= \sigma _{\frak{I}}=
\Sigma _{n}(C_{13}\rtimes C_{2}, C_{29}\rtimes C_{7}),$$ where $\sigma
=\{\sigma _{i}\mid i \in I=\{0, 1\}\cup I\}$, $\sigma _{0}=\{2, 13\}$,
$\sigma _{1}=\{7, 29\}$,
$\sigma _{i}=\{p\}$ for all $i\ne 0, 1$, and $\frak{I}$ is the class of all
$\{2, 13\}$-groups (see Example 3.15).

4. It has been proved \cite{vas, bul} that if $\mathfrak{F}$
is a hereditary
saturated formation such that, for every group $G$, the set 
 of all its
$K$-$\mathfrak{F}$-subnormal subgroups  ${\cal L}_{K, \mathfrak{F}}(G)$
 forms a sublattice of the lattice
${\cal L}(G)$, then there exists
a partition $\sigma$ of $\mathbb{P}$ such that
$\mathfrak{F}$ is $\sigma$-nilpotent, and therefore
every $K$-$\mathfrak{F}$-subnormal subgroup
of any group is $\sigma$-subnormal.

This remarkable result serves as motivation for the following natural questions.

{\bf Problem 5.3.} {\sl Let $\mathfrak{F}$ be a hereditary
saturated formation, and let $G$ be a (soluble) group. Under what conditions
 does the set
${\cal L}_{K, \mathfrak{F}}(G)$ form a sublattice of the lattice
${\cal L}(G)$?}

{\bf Problem 5.4.} {\sl Let $\mathfrak{F}$ be a hereditary saturated
 formation, and let $G$ be a (soluble) group. Suppose that the set
 ${\cal L}_{K, \mathfrak{F}}(G)$ forms a sublattice of the lattice ${\cal L}(G)$.
 Is it then true that there exists a $\sigma_{\mathfrak{F}}$-pair such that the
 set ${\cal L}_{K, \mathfrak{F}}(G)$ coincides with the
 set of all $\sigma_{\mathfrak{F}}$-subnormal subgroups of the group $G$?}


\begin{thebibliography}{s2}



\bibitem{Wi}   H. Wielandt, Zusammengesetzte Gruppen: Holders Programm heute, 
 Finite groups, Santa
Cruz Conf. 1979, \emph{Proc. Symp. Pure Math.}, {\bf 37} (1980), 161--173.


\bibitem{commun}  A. N. Skiba, On some results in the theory of
 finite partially  soluble groups, \emph{Commun. Math. Stat.},
{\bf 4}(3)  (2016), 281--309.




\bibitem{ital}  A. N. Skiba, On some arithmetic properties
of finite groups, \emph{Note di Matematica},
{\bf 36}(1)  (2016), 65--89.





\bibitem{iv} A. N.  Skiba, On $\sigma_{\frak{I}}$-properties of finite groups I, 
\emph{Problems in Physics, Mathematics, and Technics}, {\bf 2}(67) (2026), 64--71.


  
\bibitem{2026} M. Wang,  A. -M. Liu, A. N. Skiba, On two classes of sublattices of
 the subgroup lattice of  a finite group, \emph{ Mathematics,}  {\bf 14}(2)  (2026),
 3--11.







  
\bibitem{prepr2026} A. N. Skiba, On  $\sigma_{\frak{I}}$-subnormal subgroups
 of finite groups, \emph{Problems in Physics, Mathematics, and Technics}, No 1 (66) 
 (2026),    91--97.
 


\bibitem{500} O.H. Kegel,  Untergruppenverbande endlicher Gruppen, die den
 subnormalteilerverband each enthalten, \emph{Arch. Math.}. {\bf  30}(3)  (1978),
 225--228.


       


\bibitem{15}  A. Ballester-Bolinches, L. M. Ezquerro, 
Classes of Finite Groups, Springer-Verlag, Dordrecht, 2006.
        




\bibitem{mal}  A. I.  Mal'cev, \emph{Algebraic Systems}, Nauka,  Moscow, 1970.
  


\bibitem{comalg2021}  B. Hu, J. Huang, D. Song, A. N. Skiba, Finite groups with
 $K$-$\frak{F}$-subnormal Schmidt subgroup, \emph{Commun. 
 Algebra}, {\bf 49}(10) (2021), 4513--4518.
 
\bibitem{belon}  V. A. Belonogov, Finite groups all of whose 2-maximal 
 subgroups are $\pi$-decomposable,    \emph{Trudi  Instituta Matematiki i 
Mekhaniki  Uro RAN}, {\bf 20}(2) (2014), 29--43.


\bibitem{hupp} B. Huppert, \emph{Endliche Gruppen I}, Springer-Verlag, 
Berlin-Heidelberg-New York, 1967.

  


\bibitem{1}  A. N.  Skiba, On $\sigma$-subnormal
 and $\sigma$-permutable subgroups of finite groups,
\emph{J. Algebra}, {\bf 436} (2015), 1--16.







\bibitem{keg}  O. H. Kegel, Sylow-Gruppen und Subnormalteiler endlicher
  Gruppen, \emph{Math.\ Z.}, {\bf  78} (1962), 205--221.


\bibitem{desk} W. E. Deskins, On quasinormal subgroups of finite groups,
\emph{Math. Z.}, {\bf 82} (1963), 125--132.



\bibitem{vas}  A. F. Vasil'ev, S. F. Kamornikov,
V. N. Semenchuk, On Subgroup Lattices of Finite Groups,
\emph{Infinite Groups and Related Algebraic Structures},
Edited by S. N. Chernikov, 27--54, Kyiv, 1993,
Institute of Mathematics, Academy of Sciences of Ukraine.

  

\bibitem{bul}  A.~Ballester-Bolinches,
 K.~Doerk, M.D.~Perez-Ramos, On the lattice of $\mathfrak{F}$-subnormal
 subgroups, \emph{J.Algebra}, {\bf 148}  (1992), 42--52.




\end{thebibliography}
\end{document}